\documentclass[pdflatex,sn-mathphys-num]{sn-jnl}
\usepackage{amsmath, amssymb, verbatim, amscd, amsthm, mathtools}
\usepackage{color, graphicx, shortvrb}
\usepackage{enumerate}
\usepackage[all]{xy}

\theoremstyle{thmstyleone}
\newtheorem{theorem}{Theorem}[section]
\newtheorem{lemma}[theorem]{Lemma}
\newtheorem{proposition}[theorem]{Proposition}
\newtheorem{corollary}[theorem]{Corollary}

\numberwithin{equation}{section}

\newcommand{\su}[1]{\lVert #1\rVert_\infty}
\newcommand{\np}[1]{\lVert #1\rVert_{\Sigma,p}}
\newcommand{\Id}{\mathrm{id}}
\newcommand{\one}{\mathbf{1}}
\newcommand{\zero}{\mathbf{0}}
\newcommand{\RR}{\mathbb R}
\newcommand{\sphere}{S_{\Sigma,p}^{+}}

\renewcommand{\theenumi}{\arabic{enumi}}

\begin{document}

\title[Norm-additive maps]
{Norm-additive maps on positive unit spheres of $C^1([0,1])$
with $\ell^p$-sum norms}

\author*[1]{\fnm{Kazuki} \sur{Ezumi}}\email{y26e023k@mail.cc.niigata-u.ac.jp}
\author[2]{\fnm{Takeshi} \sur{Miura}}\email{miura.math.sc@niigata-u.ac.jp}
\author[3]{\fnm{Kazuki} \sur{Sato}}\email{f25a055k@mail.cc.niigata-u.ac.jp}

\affil[1]{\orgdiv{Graduate School of Integrated Arts and Sciences},
\orgname{Niigata University}, \orgaddress{\city{Niigata}, \postcode{950-2181}, \country{Japan}}}
\affil[2]{\orgdiv{Department of Mathematics, Faculty of Science},
\orgname{Niigata University}, \orgaddress{\city{Niigata}, \postcode{950-2181}, \country{Japan}}}
\affil[3]{\orgdiv{Graduate School of Science and Technology},
\orgname{Niigata University}, \orgaddress{\city{Niigata}, \postcode{950-2181}, \country{Japan}}}

\abstract{For $1\le p\le\infty$, equip the real space $C^1([0,1])$ with the
$\ell^p$-sum of the supremum norms of a function and its derivative.
We classify the surjective maps on the nonnegative, nondecreasing
part of the unit sphere that preserve the norm of every pairwise sum.
For $1<p\le\infty$, the only such maps are the identity and the
restriction of $R$, where $R(f)(t)=f(0)+f(1)-f(1-t)$.
For $p=1$, the norm of a sum depends only on the functions
$t\mapsto\|f'\|_\infty-f'(t)$ associated with its two summands.
Every surjective norm-additive map acts on these functions by
composition with a single map, either the identity or the reflection
of $[0,1]$. For each fixed associated function, the action on the
sphere points with that function is determined by an independently
chosen surjection of an explicitly determined closed interval.
In particular, surjectivity does not imply injectivity for $p=1$.}

\keywords{Norm-additive map, positive unit sphere, continuously
differentiable function, Banach--Stone theorem}
\pacs[MSC Classification]{46B20 (Primary), 46B04, 46E15 (Secondary)}

\maketitle


\section{Introduction and derivative coordinates}
Let $I=[0,1]$.
Denote by $C^1(I)$ the linear space of all continuously
differentiable real-valued functions on $I$.
For $1\le p\le\infty$, equip $C^1(I)$ with the norm
\[
  \np f=\big\|(\su{f},\su{f'})\big\|_{\ell^p_2},
\]
where $\su{\cdot}$ and $\|(\cdot,\cdot)\|_{\ell^p_2}$
denote the supremum norm on $I$
and the $\ell^p$ norm on $\mathbb{R}^2$,
respectively.
We use the cone of nonnegative,
nondecreasing functions.
Its intersection with the unit sphere is
\[
  \sphere=\{f\in C^1(I):f\ge0,\ f'\ge0,\ \np f=1\}.
\]
We call $\sphere$ the \emph{positive unit sphere} for this cone.
A map $T:\sphere\to\sphere$ is \emph{norm-additive} if
\[
 \np{T(f)+T(g)}=\np{f+g}\qquad(f,g\in\sphere).
\]

Preservation problems on positive unit spheres have been studied
for several function spaces. For example, Leung, Ng, and Wong~\cite{LNW}
showed that surjective isometries between the positive unit spheres
of spaces of continuous functions on compact Hausdorff spaces are
induced by homeomorphisms. For $C^1(I)$, Enami, Hirota, Koshimizu,
and Lin~\cite{EHKL} studied surjective isometries for the
$\ell^p$-sum of $|f(0)|$ and $\su{f'}$. For the same family of norms,
Ezumi and Miura~\cite{EM} classified surjective norm-additive maps
for $1<p\le\infty$. Their classification allows every homeomorphism
of $I$ to act by composition on the derivative, with $f(0)$ fixed.
For $p=1$, Lin~\cite{Lin} studied the same positive unit sphere
$S_{\Sigma,1}^+$ as in the present paper and proved that every
surjective isometry of this sphere is the identity.

For a function in our cone, the function term in the norm is
\[
 \su{f}
 =f(1)=f(0)+\int_0^1f'(y)\,dy.
\]
In derivative coordinates, the positivity condition couples the
terminal value to the integral of the derivative. This constraint
is what reduces the possible homeomorphisms of $I$ to the identity
and the reflection in the classifications below.
Put $\rho(t)=1-t$ and define $R:C^1(I)\to C^1(I)$ by
\[
 R(f)(t)=f(0)+f(1)-f(\rho(t))\qquad(t\in I).
\]

\begin{theorem}\label{main}
For $1<p\le\infty$, the surjective norm-additive maps
on $\sphere$ are precisely the identity
and the restriction of $R$ to $\sphere$.
\end{theorem}

To check that $R$ has the stated property,
let $f$ be in the cone.
The function $R(f)$ has the same initial and terminal values as $f$,
and $R(f)'=f'\circ\rho\ge0$. Hence $R(f)$ is in the cone, and
\[
 \su{R(f)}=R(f)(1)=f(1)=\su{f},\qquad \su{R(f)'}=\su{f'}.
\]
The same calculation applies to $f+g$ when $f,g$ are in the cone. As $R$ is linear, this proves norm-additivity on $\sphere$. The identity $R^2=\Id$ gives surjectivity.

The case $p=1$ exhibits a different behavior within the sphere.
For $f\in S_{\Sigma,1}^+$, put $a_f=\su{f'}\one-f'$,
where $\one$ is the constant function with value one.
The norm of $f+g$ depends only on $a_f$ and $a_g$.
Theorem~\ref{onecase} shows that the functions $a_f$ are transformed
by composition with a common $\phi\in\{\Id,\rho\}$. Among the sphere
points sharing a given $a_f$, the parameter $\su{f'}$ can be transformed
by an arbitrary surjection of its admissible interval. This gives a
complete classification at $p=1$, including noninjective examples.

For $1<p<\infty$, we first pass to derivative coordinates and recover
the supremum norm of sums of derivatives from the original norm data.
In Section~\ref{distance-section}, we use these norms of sums to
recover the supremum distance between derivatives and then apply
Mankiewicz's theorem and the Banach--Stone theorem to obtain a
composition representation.
Section~\ref{peak-section} treats $p=\infty$ and develops a
point-evaluation argument that also applies at $p=1$.
Section~\ref{one-section} uses that argument to classify the maps
at $p=1$.

The derivative coordinates used below are available for every finite
exponent. Their defining constraint comes from the requirement that
the terminal value be large enough to make the reconstructed
function nonnegative at $0$.

\subsection*{Derivative coordinates for $1\le p<\infty$}

Let $C(I)$ be the Banach space of all real-valued
continuous functions on $I$.
We denote by $\zero$ and $\one$
the constant functions zero and one on $I$.
Write $C(I)_+=\{u\in C(I):u\ge0\}$ and
\[
J(u)=\int_0^1u(y)\,dy
\qquad(u\in C(I)).
\]
For the rest of this subsection assume $1\le p<\infty$, and put
\[
 D_p=\{u\in C(I)_+: J(u)^p+\su{u}^p\le1\}.
\]
For $u\in D_p$, define
\[
 c(u)=(1-\su{u}^p)^{1/p},\qquad
 \Gamma(u)(t)=c(u)-\int_t^1 u(y)\,dy\qquad(t\in I).
\]
The scalar $c(u)$ will be the terminal value of the sphere point whose derivative is $u$.

\begin{lemma}\label{coords}
The derivative map $\partial_p(f)=f'$ is a bijection from $\sphere$
onto $D_p$, with inverse $\Gamma$. In particular, $f(1)=c(f')$
for every $f\in\sphere$.
\end{lemma}
\begin{proof}
Let $f\in\sphere$.
Then $f$ is nonnegative and nondecreasing. Thus
\[
 f(1)^p+\su{f'}^p=1,\qquad J(f')=f(1)-f(0)\le f(1).
\]
It follows that $J(f')^p+\su{f'}^p\leq f(1)^p+(1-f(1)^p)=1$.
Hence $f'\in D_p$ and $f(1)=c(f')$.
Thus $\partial_p$ is a map from $\sphere$ into
$D_p$.
The fundamental theorem of calculus now gives
\[
 \Gamma(f')(t)
 =f(1)-\int_t^1 f'(y)\,dy
 =f(t)
 \qquad(t\in I).
\]
Thus $\Gamma\circ\partial_p$ is the identity
map on $\sphere$.
This also proves injectivity of $\partial_p$.

Conversely, let $u\in D_p$. Its defining inequality gives
$J(u)\le(1-\su{u}^p)^{1/p}=c(u)$,
so $\Gamma(u)(0)=c(u)-J(u)\ge0$.
Since $\Gamma(u)'=u\ge0$,
the function $\Gamma(u)$ is nonnegative and nondecreasing,
with $\su{\Gamma(u)}=\Gamma(u)(1)=c(u)$. Consequently
\[
 \np{\Gamma(u)}^p=c(u)^p+\su{u}^p=1 .
\]
Thus $\Gamma(u)\in\sphere$
and $\partial_p(\Gamma(u))=u$,
which proves surjectivity of $\partial_p$
and the inverse formula.
\end{proof}

Fix a surjective norm-additive map
$T:\sphere\to\sphere$.
Define a map $\Phi\colon D_p\to D_p$ by
\[
 \Phi=\partial_p\circ T\circ\Gamma.
\]
By Lemma~\ref{coords},
$\Phi$ is a well-defined map.
\[
\begin{CD}
\sphere@>{T}>>\sphere\\
@A{\Gamma}AA
@VV{\partial_p}V\\
D_p@>>{\Phi}>D_p
\end{CD}
\]
For $u,v\in D_p$, put
\[
 N(u,v)=\np{\Gamma(u)+\Gamma(v)}.
\]

\begin{lemma}\label{transport}
The map $\Phi:D_p\to D_p$ is surjective. For all $u,v\in D_p$,
\begin{align}
  N(\Phi(u),\Phi(v))&=N(u,v),\label{invariant}\\
  N(u,v)^p&=(c(u)+c(v))^p+\su{u+v}^p.\label{kernel}
\end{align}
\end{lemma}
\begin{proof}
By Lemma~\ref{coords}, $\Gamma$
and $\partial_p$ are bijections
with $\Gamma^{-1}=\partial_p$.
Since $T$ is surjective, so is $\Phi$,
and $\Gamma(\Phi(u))=T(\Gamma(u))$
by the defining property of $\Phi$.
Hence
\[
 N(\Phi(u),\Phi(v))
 =\np{T(\Gamma(u))+T(\Gamma(v))}
 =\np{\Gamma(u)+\Gamma(v)}=N(u,v).
\]
For the second assertion, the sum
$\Gamma(u)+\Gamma(v)$ is nonnegative
and nondecreasing,
since $\Gamma(u),\Gamma(v)\in\sphere$.
Its supremum norm is its terminal value
$\Gamma(u)(1)+\Gamma(v)(1)=c(u)+c(v)$,
and its derivative is $u+v$.
Substitution in the definition of $\np{\cdot}$ proves~\eqref{kernel}.
\end{proof}

\subsection*{Recognizing zero and the two terms of the norm}

For the rest of this section assume $1<p<\infty$.
Equation~\eqref{invariant} gives the invariance of $N$
under $\Phi$;
our next objective is to recover the term $\su{u+v}$ in~\eqref{kernel}.
We first identify the zero derivative using only $N$.
For each $v\in D_p$, define
\[
 H(v)=\{u\in D_p:N(u,v)=2\}.
\]
We have $v\in H(v)$ since
$N(v,v)=2\np{\Gamma(v)}=2$.

\begin{lemma}\label{singleton}
For $v\in D_p$, $H(v)=\{v\}$ if and only if $v=\zero$.
\end{lemma}
\begin{proof}
Suppose $u\in H(\zero)$.
Then $N(u,\zero)=2$.
By the defining property of $c$,
we obtain $c(u)^p+\su{u}^p=1$
and $c(\zero)=1$.
Thus, both $(c(u),\su{u})$ and $(1,0)$ are
unit vectors in 
the $\ell^p$-space on $\mathbb{R}^2$.
By~\eqref{kernel}, the norm of their sum is
\[
\|(c(u),\su{u})+(1,0)\|_{\ell^p_2}
=\big((c(u)+c(\zero))^p+\su{u}^p\big)^{1/p}
=N(u,\zero)=2.
\]
The midpoint of $(c(u),\su{u})$ and $(1,0)$
therefore also has norm one.
Strict convexity of $\ell^p_2$ gives
$(c(u),\su{u})=(1,0)$, so $u=\zero$.
Hence $H(\zero)\subseteq\{\zero\}$.
As $\zero\in H(\zero)$ by \eqref{kernel},
this proves $H(\zero)=\{\zero\}$.

Suppose now that $v\ne\zero$,
and take $x_0\in I$ with $v(x_0)=\su{v}>0$.
By continuity there is $x_1\in I\setminus\{x_0\}$
with $v(x_1)>0$. Choose a continuous function
$h:I\to I$ with $h(x_0)=1$ and $h(x_1)=0$,
and put $w=hv$.
Since $0\le w\le v$, we have
$J(w)\leq J(v)$.
Thus
$J(w)^p+\su{w}^p\leq J(v)^p+\su{v}^p\leq1$,
proving $w\in D_p$.
At $x_1$ we have $w(x_1)\ne v(x_1)$;
at $x_0$ both functions take the value $\su{v}$.
Hence
\[
 \su{w}=\su{v},\qquad c(w)=c(v),\qquad
\su{w+v}=2\su{v}.
\]
By~\eqref{kernel},
$N(w,v)^p=2^p(c(v)^p+\su{v}^p)=2^p$.
Thus $w$ and $v$ are distinct elements of $H(v)$.
This proves that $H(v)\neq\{v\}$
if $v\neq\zero$.
\end{proof}

\begin{lemma}\label{zero}
For each $v\in D_p$, $\Phi(H(v))=H(\Phi(v))$.
In particular, $\Phi(\zero)=\zero$.
\end{lemma}
\begin{proof}
If $u\in H(v)$, equation~\eqref{invariant} gives
$N(\Phi(u),\Phi(v))=2$, so $\Phi(u)\in H(\Phi(v))$.
Thus $\Phi(H(v))\subseteq H(\Phi(v))$.
For the reverse inclusion, let $w\in H(\Phi(v))$.
By surjectivity of $\Phi$, take $u\in D_p$ with $\Phi(u)=w$. Equation~\eqref{invariant} now gives
\[
 N(u,v)=N(w,\Phi(v))=2.
\]
Thus $u\in H(v)$, and $w=\Phi(u)\in\Phi(H(v))$.
Therefore $H(\Phi(v))\subseteq\Phi(H(v))$,
which proves $\Phi(H(v))=H(\Phi(v))$.

With $v=\zero$, the established equality
and Lemma~\ref{singleton} give
\[
 H(\Phi(\zero))=\Phi(H(\zero))
=\Phi(\{\zero\})=\{\Phi(\zero)\}.
\]
Applying Lemma~\ref{singleton}
to the element $\Phi(\zero)$
proves that $\Phi(\zero)=\zero$.
\end{proof}

\begin{lemma}\label{individual}
For every $u\in D_p$, $c(\Phi(u))=c(u)$ and $\su{\Phi(u)}=\su{u}$.
\end{lemma}
\begin{proof}
Lemma~\ref{zero} allows us to use the same zero element on both sides of~\eqref{invariant}:
\[
 N(\Phi(u),\zero)=N(\Phi(u),\Phi(\zero))=N(u,\zero).
\]
For $w\in D_p$,
equation~\eqref{kernel} and
$\su{w}^p=1-c(w)^p$ give
\[
 N(w,\zero)^p
 =(c(w)+1)^p+1-c(w)^p.
\]
Define $\varphi_p\colon I\to\mathbb{R}$ by
$\varphi_p(s)=(s+1)^p+1-s^p$,
and then
$N(w,\zero)^p=\varphi_p(c(w))$.
Since $p>1$, we have
\[
 \varphi_p'(s)=p\big((s+1)^{p-1}-s^{p-1}\big)>0
 \qquad(0<s<1).
\]
Thus $\varphi_p$ is strictly increasing on $I$.
The equality of the two values of
$N(\Phi(u),\zero)$ and $N(u,\zero)$ gives
$\varphi_p\big(c(\Phi(u))\big)=\varphi_p(c(u))$.
Since $\varphi_p$ is strictly increasing,
$c(\Phi(u))=c(u)$.
It follows that
\[
 \su{\Phi(u)}^p
 =1-c(\Phi(u))^p
 =1-c(u)^p
 =\su{u}^p.
\]
This proves the second assertion.
\end{proof}

\begin{corollary}\label{finitefirst}
For all $u,v\in D_p$,
\[
 \su{\Phi(u)+\Phi(v)}=\su{u+v}.
\]
\end{corollary}
\begin{proof}
In $N(\Phi(u),\Phi(v))^p=N(u,v)^p$,
expand both sides by~\eqref{kernel}.
Lemma~\ref{individual} shows that
the terms $\big(c(\Phi(u))+c(\Phi(v))\big)^p$
and $(c(u)+c(v))^p$ agree.
Subtraction gives equality of the $p$-th powers
of the two asserted norms.
\end{proof}

At $p=1$, equation~\eqref{kernel} gives
$N(u,\zero)=2$ for every $u\in D_1$;
thus $H(\zero)=D_1$.
This explains the strict lower bound on $p$
in the argument recovering the two terms.

\section{Recovering the supremum distance and the form of the map}
\label{distance-section}
Corollary~\ref{finitefirst} gives preservation of the supremum norm
of sums of derivatives under $\Phi$ for $1<p<\infty$. We now recover
the distance between two derivatives $u$ and $v$ from the norms of
$u+w$ and $v+w$ as $w$ varies over $D_p$. Hatori and Oi~\cite{HO}
use norms of positive translates to recover distances on positive
cones of $C^*$-algebras. In our setting the translates are restricted
by the defining inequality of $D_p$. We therefore concentrate a
test function near a point where $|u-v|$ attains its maximum,
so that its height can be kept close to one while its integral
is small.

\begin{lemma}\label{recover}
Let $1\le p<\infty$. For all $u,v\in D_p$,
\begin{equation}\label{formula}
 \su{u-v}
 =\sup_{w\in D_p}\big|\su{u+w}-\su{v+w}\big|.
\end{equation}
\end{lemma}
\begin{proof}
For every $w\in D_p$, the reverse triangle inequality gives
\[
 \big|\su{u+w}-\su{v+w}\big|
 \le\su{u-v}.
\]
For the opposite inequality, choose $x\in I$ with $|u(x)-v(x)|=\su{u-v}$.
If $u\in D_p$ is nonzero, nonnegativity and continuity imply
$J(u)>0$.
Hence $\su{u}^p\le1-J(u)^p<1$,
which is trivial for $u=\zero$.
By the same reasoning, $\su{v}<1$.
We can therefore choose a height $r$ such that
\[
 \max\{\su{u},\su{v}\}<r<1.
\]
For $n\in\mathbb{N}$
put $b_n(t)=\max\{1-n|t-x|,0\}$ for $t\in I$,
and $w_n=rb_n$.
These functions are continuous on $I$,
including when $x$ is an endpoint.
We have $w_n(x)=r=\su{w_n}$ and $J(w_n)\le r/n$.
Since $r<1$, for all sufficiently large $n$,
\[
 J(w_n)^p+\su{w_n}^p\le\left(\frac{r}{n}\right)^p+r^p\le1.
\]
This proves that the tests used below belong to $D_p$.

For $z=u$ or $z=v$,
evaluation at $x$ gives
$z(x)+r\le\su{z+w_n}$.
If $|t-x|>1/n$, then
$|z(t)+w_n(t)|\le\su{z}<r$.
If $|t-x|\le1/n$, then
\[
|z(t)+w_n(t)|
\leq\sup\{z(s):s\in I,\ |s-x|\le1/n\}+r.
\]
Let $\varepsilon>0$ be arbitrary.
By continuity,
$\sup\{z(s):s\in I,\ |s-x|\le1/n\}<z(x)+\varepsilon$
for sufficiently large $n$.
For such $n\in\mathbb{N}$
and $t\in I$ with $|t-x|\le1/n$,
we have $|z(t)+w_n(t)|\leq z(x)+\varepsilon+r$.
Therefore
\[
z(x)+r\le\su{z+w_n}\leq z(x)+r+\varepsilon
\]
for sufficiently large $n$.
Without loss of generality, we may assume
that $u(x)-v(x)=\su{u-v}$.
Consequently,
\[
\su{u-v}-\varepsilon
=(u(x)+r)-(v(x)+r)-\varepsilon
\le\su{u+w_n}-\su{v+w_n}.
\]
The supremum in~\eqref{formula} is
at least $\su{u-v}$.
\end{proof}

\begin{corollary}\label{isometry}
If $1<p<\infty$, then $\Phi$ is a surjective isometry of $D_p$ for the supremum norm. In particular, it is injective.
\end{corollary}
\begin{proof}
Fix $u,v\in D_p$. Apply Lemma~\ref{recover} to $\Phi(u),\Phi(v)$. In the supremum, every test function can be written as $\Phi(w)$ by surjectivity of $\Phi$. Thus
\begin{align*}
 \su{\Phi(u)-\Phi(v)}
 &=\sup_{w\in D_p}\big|\su{\Phi(u)+\Phi(w)}-\su{\Phi(v)+\Phi(w)}\big|\\
 &=\sup_{w\in D_p}\big|\su{u+w}-\su{v+w}\big|=\su{u-v},
\end{align*}
where the second equality uses Corollary~\ref{finitefirst} and the last uses Lemma~\ref{recover} again.
\end{proof}

Corollary~\ref{isometry} gives a surjective isometry on $D_p$.
The next proposition shows how to extend such an isometry to $C(I)$
and obtain a composition representation on $D_p$ when it fixes zero.

\begin{proposition}\label{composition}
Let $1\le p<\infty$ and let $U:D_p\to D_p$ be a surjective
supremum-norm isometry with $U(\zero)=\zero$.
There exists a homeomorphism $\phi:I\to I$ such that
\[
 U(u)=u\circ\phi\qquad(u\in D_p).
\]
\end{proposition}
\begin{proof}
We first verify that $D_p$ is a convex body
in real $C(I)$ with the supremum norm.
It is closed because its defining inequalities are closed.
For $u,v\in D_p$ and $0\le\lambda\le1$,
let $z=\lambda u+(1-\lambda)v$.
Then $z\ge0$, $J(z)=\lambda J(u)+(1-\lambda)J(v)$,
and $\su{z}\le\lambda\su{u}+(1-\lambda)\su{v}$.
Monotonicity on the positive quadrant and
the triangle inequality in $\ell_2^p$ give
\[
 \big\|(J(z),\su{z})\big\|_{\ell^p_2}
 \le\lambda\big\|(J(u),\su{u})\big\|_{\ell^p_2}
 +(1-\lambda)\big\|(J(v),\su{v})\big\|_{\ell^p_2}\le1.
\]
Thus $z\in D_p$. To see that $D_p$ has interior, choose $a>0$
so that $2a<2^{-1/p}$.
Choose $\delta$ with $0<\delta<a$. Then
$a+\delta<2a<2^{-1/p}$.
If $v\in C(I)$ satisfies $\su{v-a\one}<\delta$,
then $v\ge0$, and both $J(v)$ and $\su{v}$ are
at most $a+\delta$.
Hence $J(v)^p+\su{v}^p\le2(a+\delta)^p<1$.
This shows that $D_p$ contains the ball
centered at $a\one$ with radius $\delta$.
Therefore $D_p$ has interior.

Mankiewicz's theorem~\cite{M} extends $U$ to a surjective affine isometry $L:C(I)\to C(I)$. As $L(\zero)=U(\zero)=\zero$, the extension is real-linear. The real Banach--Stone theorem (see~\cite[Chapter~2]{FJ}) gives a homeomorphism $\phi:I\to I$ and a continuous sign function $\eta:I\to\{-1,1\}$ satisfying
\[
 L(v)(t)=\eta(t)v(\phi(t))\qquad(v\in C(I),\ t\in I).
\]
For the constant function $a\one\in D_p$ chosen above, $L(a\one)=U(a\one)\ge0$. Hence $\eta(t)a\ge0$ at every $t$. Since $a>0$, this forces $\eta(t)=1$ on $I$. Restricting the representation to $D_p$ proves the assertion.
\end{proof}

\begin{lemma}\label{integrals}
Let $1\le p<\infty$, and let $\phi:I\to I$ be a homeomorphism such that $u\circ\phi\in D_p$ for every $u\in D_p$. Then $J(h\circ\phi)=J(h)$ for every $h\in C(I)_+$.
\end{lemma}
\begin{proof}
First we prove the inequality $J(h\circ\phi)\le J(h)$. It holds for $h=\zero$. For $h\ne\zero$, put
\[
 s=\big(J(h)^p+\su{h}^p\big)^{-1/p}.
\]
Since $J(sh)=sJ(h)$ and $\su{sh}=s\su{h}$,
we obtain $sh\in D_p$ and $J(sh)^p+\su{sh}^p=1$.
By assumption $s(h\circ\phi)=(sh)\circ\phi\in D_p$, so
\[
 J(h\circ\phi)^p+\su{h\circ\phi}^p\le s^{-p}=J(h)^p+\su{h}^p.
\]
Since $\phi$ is surjective,
$\su{h\circ\phi}=\su{h}$,
giving $J(h\circ\phi)\le J(h)$.
Apply the same inequality to the nonnegative function
$k=\su{h}\one-h$. Since $J(\one)=1$, it gives
\[
 \su{h}-J(h\circ\phi)=J(k\circ\phi)\le J(k)=\su{h}-J(h).
\]
This proves the opposite inequality.
\end{proof}

\begin{lemma}\label{interval}
If a homeomorphism $\phi:I\to I$ satisfies
$J(h\circ\phi)=J(h)$ for every $h\in C(I)_+$,
then $\phi=\Id$ or $\phi=\rho$,
where $\rho(t)=1-t$ for $t\in I$.
\end{lemma}
\begin{proof}
Let $m$ be Lebesgue measure
and define $\nu(E)=m(\phi^{-1}(E))$
for Borel sets $E\subseteq I$.
Then $\int h\,d\nu=J(h\circ\phi)=J(h)=\int h\,dm$
for every nonnegative continuous $h$,
and hence for every real continuous $h$
by writing it as a difference of its positive
and negative parts.
Uniqueness in the Riesz representation theorem
gives $\nu=m$.

An interval homeomorphism is either
strictly increasing or strictly decreasing.
In the increasing case
$\phi^{-1}([0,t])=[0,\phi^{-1}(t)]$
for every $t\in I$. Therefore
\[
 t=m([0,t])=m(\phi^{-1}([0,t]))=\phi^{-1}(t)\qquad(t\in I).
\]
In the decreasing case
$\phi^{-1}([0,t])=[\phi^{-1}(t),1]$
for $t\in I$,
so the same measure identity gives
$t=1-\phi^{-1}(t)$.
These two identities yield the stated alternatives.
\end{proof}

\begin{proof}[\textbf{Proof of Theorem~\ref{main} for $1<p<\infty$}]
Lemma~\ref{zero} and Corollary~\ref{isometry} show that
$\Phi$ satisfies the hypotheses of Proposition~\ref{composition}.
Hence $\Phi(u)=u\circ\phi$ for a homeomorphism $\phi$ of $I$.
Because $\Phi(D_p)\subseteq D_p$,
Lemma~\ref{integrals} gives integral preservation,
and Lemma~\ref{interval} gives $\phi=\Id$ or $\rho$.

Let $f\in\sphere$.
By the definition of $\Phi$ and $\Gamma$,
we obtain
$T(f)'=\Phi(f')=f'\circ\phi$
and $T(f)=\Gamma(\Phi(f'))$.
Lemma~\ref{coords} and the defining property
of $\Gamma$ give
\[
 T(f)(1)=c(\Phi(f'))=c(f')=f(1),
\]
where the middle equality for the terminal value
uses Lemma~\ref{individual}. Thus
\[
 T(f)(t)=f(1)-\int_t^1 f'(\phi(y))\,dy.
\]
For $\phi=\Id$ this is $f(t)$.
For $\phi=\rho$ the integral is
\[
\int_t^{1}f'(1-y)\,dy
=\int_0^{1-t} f'(s)\,ds=f(1-t)-f(0),
\]
giving $T(f)(t)=f(0)+f(1)-f(1-t)$.
The converse was verified immediately
after the statement of the theorem.
\end{proof}

\section{Recovering point evaluations and the case of the maximum norm}
\label{peak-section}

For $p=\infty$ and $p=1$, the norm of a sum of two sphere points can
be represented as the supremum norm of a sum of two nonnegative
continuous functions. We first recover the point evaluations of
these functions by the same argument for both exponents. We then
use the resulting representation to finish the proof of
Theorem~\ref{main} for $p=\infty$.

\subsection*{The two functions used to represent the norm of a sum}
Fix $p\in\{1,\infty\}$ and let $T:\sphere\to\sphere$ be surjective and
norm-additive.
For each $f\in\sphere$ we will associate a function $f^*$ with $f$.
Its domain $I_p$, defined below,
and its formula depend on the fixed exponent $p$.
For a continuous function $h$ on a compact space $K$, write
$\|h\|_{\infty,K}=\max_{x\in K}|h(x)|$. When $K=I$, this is $\su h$.

\smallskip
\noindent\textit{The case $p=\infty$.}
Adjoin one isolated point $\omega$ to $I$ and put $I_\infty=I\sqcup\{\omega\}$,
with the disjoint union topology. For $f\in S_{\Sigma,\infty}^+$ define
$f^*:I_\infty\to\mathbb R$ by
\[
 f^*(x)=
 \begin{cases}
  f'(x),&x\in I,\\
  f(1),&x=\omega .
 \end{cases}
\]
This is continuous because $f'$ is continuous on $I$ and $\omega$ is isolated.
Since $f$ is nonnegative and nondecreasing, $\su{f}=f(1)$.
Thus $f^*\ge0$ and $\|f^*\|_{\infty,I_\infty}=\max\{\su{f'},f(1)\}=1$.
For any $f,g\in S_{\Sigma,\infty}^+$ we likewise have
\[
 \|f^*+g^*\|_{\infty,I_\infty}
 =\max\{\su{f'+g'},f(1)+g(1)\}
 =\|f+g\|_{\Sigma,\infty}.
\]

\smallskip
\noindent\textit{The case $p=1$.}
Put $I_1=I$. For $f\in S_{\Sigma,1}^+$ define
$f^*:I\to\mathbb R$ by
\[
 f^*(t)=f(1)+f'(t)\qquad(t\in I).
\]
The sphere equation gives $f(1)+\su{f'}=1$. It follows that $f^*$
is nonnegative, continuous, and has supremum one. For $f,g\in S_{\Sigma,1}^+$,
the function $f'+g'$ is nonnegative. Adding a nonnegative constant to it
adds the same constant to its supremum. Hence
\begin{equation}\label{sumform}
 \|f^*+g^*\|_{\infty,I_1}
 = f(1)+g(1)+\su{f'+g'}
 = \|f+g\|_{\Sigma,1}.
\end{equation}
Two different sphere points may give the same function $f^*$.
For example, $f(t)=1$ and $g(t)=t/2$ both belong to $S_{\Sigma,1}^+$,
and $f^*=g^*=\one$. In what follows $T$ acts on the original sphere points.
The notation $T(f)^*$ means the function associated with $T(f)$
by the formula for the same exponent $p$.

In both cases, the identity just proved and norm-additivity of $T$ give
\begin{equation*}\tag{S}\label{endpoint-sums}
 \|T(f)^*+T(g)^*\|_{\infty,I_p}
 =\|T(f)+T(g)\|_{\Sigma,p}
 =\|f+g\|_{\Sigma,p}
 =\|f^*+g^*\|_{\infty,I_p}.
\end{equation*}
We will use this equality first to identify where $f^*$ takes the value one,
and then to recover its value at every point of $I_p$.

\subsection*{Test functions concentrated at a prescribed point}
Fix $x\in I_p$. We need sphere points $g_n$ for which $g_n^*$ takes
the value one only at $x$ and tends uniformly to zero outside every
neighborhood of $x$. The following construction gives the tests for both
exponents.

If $x\in I$, use the triangular functions from the proof of Lemma~\ref{recover} and put,
for each $n\in\mathbb{N}$,
\[
 b_n(t)=\max\{1-n|t-x|,0\},\qquad
 q_n(t)=\int_0^t b_n(y)\,dy,\qquad
 \beta_n=J(b_n).
\]
Then $q_n'=b_n$, $\su{q_n}=q_n(1)=\beta_n$, $\su{b_n}=1$ and
$0<\beta_n\le 1/n$. At $p=\infty$ take $g_n=q_n$.
Its norm is
\[
\|g_n\|_{\Sigma,\infty}
=\max\{\su{q_n},\su{q_n'}\}
=\max\{\beta_n,1\}=1.
\]
The associated function $g_n^*$ equals $b_n$ on $I$
and takes the value $\beta_n$ at $\omega$.
Since $b_n(t)<1$ for $t\in I\setminus\{x\}$,
its integral $\beta_n$ is strictly less than one.
As $b_n(x)=1$, the function $g_n^*$ attains its maximum
only at $x$.
For each neighborhood $V$ of $x$ in $I_\infty$,
$b_n$ vanishes on $I\setminus V$ for sufficiently
large $n$, and $\beta_n\to0$ at $\omega$.

At $p=1$ take $g_n=q_n/(1+\beta_n)$.
Since $\|q_n\|_{\Sigma,1}=\su{q_n'}+\su{q_n}=1+\beta_n$,
this point belongs to $S_{\Sigma,1}^+$, and
\[
 g_n^*(t)=g_n(1)+g_n'(t)
 =\frac{\beta_n+b_n(t)}{1+\beta_n}\qquad(t\in I).
\]
This function takes the value one exactly at $x$.
Outside any fixed neighborhood of $x$
its value is $\beta_n/(1+\beta_n)$ for all
sufficiently large $n$.
Since $0<\beta_n\le1/n$,
$g_n^*$ converges uniformly to zero there.

Finally, if $p=\infty$ and $x=\omega$, take $g_n=\one$ for every $n$.
Then $g_n^*(\omega)=1$ and $g_n^*$ vanishes on $I$.

\subsection*{From maximum sets to point evaluations}
For each $f\in\sphere$, define two sets
\[
 M(f)=\{x\in I_p:f^*(x)=1\},\qquad
 G(f)=\{h\in\sphere:\np{f+h}=2\}.
\]
Thus the elements of $M(f)$ are points of $I_p$, whereas the elements of
$G(f)$ are functions in the original sphere. Each $M(f)$ is nonempty
by compactness. The tests constructed above show that every singleton
$\{x\}\subseteq I_p$ occurs as $M(g)$ for some $g\in\sphere$.

\begin{lemma}\label{maxsets}
For the fixed exponent $p\in\{1,\infty\}$ and the given map $T$, there is a
bijection $\sigma:I_p\to I_p$ such that for every $f\in\sphere$ and $x\in I_p$,
\[
 x\in M(f)\quad\Longleftrightarrow\quad \sigma(x)\in M(T(f)).
\]
\end{lemma}
\begin{proof}
Let $f,g\in\sphere$.
Because $0\le f^*,g^*\le1$ on the compact space $I_p$, their sum
has norm two precisely when the two functions take the value one at a
common point. The norm formula for $f+g$ therefore gives
\[
 g\in G(f)\quad\Longleftrightarrow\quad M(f)\cap M(g)\ne\emptyset.
\]
Suppose that $M(f)\subseteq M(g)$.
For each $h\in G(f)$, we have
\[
\emptyset\neq M(f)\cap M(h)\subseteq M(g)\cap M(h),
\]
proving $h\in G(g)$.
Therefore $M(f)\subseteq M(g)$ implies
$G(f)\subseteq G(g)$.
Conversely, if $x\in M(f)\setminus M(g)$, choose $e\in\sphere$
with $M(e)=\{x\}$.
Then $e\in G(f)\setminus G(g)$.
This proves the equivalence of the two inclusions:
\[
 M(f)\subseteq M(g)\quad\Longleftrightarrow\quad
 G(f)\subseteq G(g).
\]

Norm-additivity gives $e\in G(f)$ if and only if $T(e)\in G(T(f))$.
The surjectivity of $T$ now gives $T(G(f))=G(T(f))$.
Consequently $G(f)\subseteq G(g)$ implies $G(T(f))\subseteq G(T(g))$.
Conversely, if the latter inclusion holds and $e\in G(f)$, then
$T(e)\in G(T(f))\subseteq G(T(g))$, so $e\in G(g)$.
This proves that
\[
 G(f)\subseteq G(g)
 \quad\Longleftrightarrow\quad
 G(T(f))\subseteq G(T(g)).
\]
Returning to the maximum sets, we conclude that
\[
 M(f)\subseteq M(g)\quad\Longleftrightarrow\quad
 M(T(f))\subseteq M(T(g)).
\]

On the collection $\mathcal{M}=\{M(f):f\in\sphere\}$,
consider a map $T_*\colon\mathcal{M}\to\mathcal{M}$,
defined by $T_*(M(f))=M(T(f))$
for $M(f)\in\mathcal{M}$.
Applying the last equivalence to both inclusions
shows that $T_*$ is well-defined and injective.
It preserves and reflects
inclusion, and it is onto because $T$ is onto. Every member of $\mathcal M$
contains a singleton which itself belongs to $\mathcal M$.
Its minimal members under inclusion are therefore exactly the singletons.
The bijection $T_*$ permutes those minimal members. Define $\sigma(x)$
by $T_*(\{x\})=\{\sigma(x)\}$. This defines a bijection of $I_p$.
Applying $T_*$ to the inclusion $\{x\}\subseteq M(f)$ gives the assertion.
\end{proof}

\begin{lemma}\label{peaklemma}
Let $\sigma$ be as in Lemma~\ref{maxsets}.
Then $\phi=\sigma^{-1}$ is a
homeomorphism of $I_p$ and
$T(f)^*=f^*\circ\phi$ for all $f\in\sphere$.
\end{lemma}
\begin{proof}
Fix $f\in\sphere$ and $x\in I_p$. We first prove
\begin{equation}\label{eval-inf}
 f^*(x)+1
 =\inf\{\|f^*+g^*\|_{\infty,I_p}:g\in\sphere,\ x\in M(g)\}.
\end{equation}
For every $g$ in this infimum, evaluation at $x$ gives the lower bound
$f^*(x)+g^*(x)=f^*(x)+1$.
For the other direction, let $\varepsilon>0$ and
choose an open neighborhood $V$ of $x$
on which $f^*<f^*(x)+\varepsilon$.
Take a sequence $g_n$ constructed above for $x$.
For large $n$, $g_n^*\le\varepsilon$
outside $V$, since $g_n^*$ converges
uniformly to zero there.
On $V$ the sum
$f^*+g_n^*$ is bounded by $f^*(x)+1+\varepsilon$.
On $I_p\setminus V$ it is bounded by $1+\varepsilon$.
Since $x\in M(g_n)$, these bounds prove that
\[
 f^*(x)+1
 \leq
 \|f^*+g_n^*\|_{\infty,I_p}
 \le
 f^*(x)+1+\varepsilon.
\]
This proves \eqref{eval-inf}.

Let $\mathcal E_x=\{g\in\sphere:x\in M(g)\}$. By Lemma~\ref{maxsets},
$g\in\mathcal E_x$ if and only if $T(g)\in\mathcal E_{\sigma(x)}$.
Surjectivity of $T$ therefore gives $T(\mathcal E_x)=\mathcal E_{\sigma(x)}$,
and~\eqref{eval-inf} and \eqref{endpoint-sums} give
\begin{align*}
 T(f)^*(\sigma(x))+1
 &=\inf_{T(g)\in\mathcal{E}_{\sigma(x)}}\|T(f)^*+T(g)^*\|_{\infty,I_p}\\
 &=\inf_{g\in\mathcal{E}_x}\|f^*+g^*\|_{\infty,I_p}
 =f^*(x)+1.
\end{align*}
Replacing $x$ by $\sigma^{-1}(y)$
proves the formula for $T(f)^*(y)$.

To prove continuity of $\phi$,
let $W$ be an open neighborhood of $x$
with nonempty complement.
Choose $h\in\sphere$ such that $M(h)=\{x\}$.
By compactness,
$\max_{t\in I_p\setminus W}h^*(t)<1$.
Choose $c$ so that
$\max_{t\in I_p\setminus W}h^*(t)<c<1$.
Then $x\in\{t\in I_p:h^*(t)>c\}\subseteq W$.
Since $T(h)^*=h^*\circ\phi$,
\[
\phi^{-1}(\{t\in I_p:h^*(t)>c\})
=\{t\in I_p:T(h)^*(t)>c\},
\]
and it is open.
Thus $\phi$ is continuous.
Since $I_p$ is compact Hausdorff, the continuous
bijection $\phi$ is a homeomorphism.
\end{proof}

\subsection*{The isolated point records the terminal value}
We now specialize to $p=\infty$. Identify a function on $I_\infty$
with the pair $(u,s)$ consisting of its restriction $u$ to $I$ and its
value $s$ at $\omega$. Thus $f^*$ is represented by $(f',f(1))$.

\begin{lemma}\label{maxcoords}
The map $f\mapsto f^*=(f',f(1))$ is a bijection from $S_{\Sigma,\infty}^+$
onto the set of pairs
\[
 \{(u,s):u\in C(I),\ 0\le u\le1,\ J(u)\le s\le1,\ \max\{\su{u},s\}=1\}.
\]
\end{lemma}
\begin{proof}
For $f\in S_{\Sigma,\infty}^+$, put $u=f'$ and $s=f(1)$.
Monotonicity gives
$\su{f}=s$, and $f(0)=s-J(u)\ge0$.
The sphere equation gives $\max\{\su{u},s\}=1$.
Thus $f\mapsto f^*$ is a well-defined map
on 
$S_{\Sigma,\infty}^+$.
Conversely, given such a pair $(u,s)$, set
\[
 f(t)=s-\int_t^1u(y)\,dy\qquad(t\in I).
\]
Its initial value is $s-J(u)\ge0$ and its derivative is $u\ge0$.
Thus $f$ is nonnegative and nondecreasing,
and its norm is
$\max\{\su{f'},f(1)\}=\max\{\su{u},s\}=1$.
This constructs a sphere point
with the given pair.
The integral formula
also proves injectivity of the map.
\end{proof}

\begin{proof}[\textbf{Proof of Theorem~\ref{main} for $p=\infty$}]
Write $\psi$ for the homeomorphism of $I_\infty$ supplied by
Lemma~\ref{peaklemma}. Because $\omega$ is the unique isolated point,
$\psi(\omega)=\omega$, and the restriction $\phi=\psi|_I$ is a homeomorphism of $I$.
Evaluating $T(f)^*=f^*\circ\psi$ on the two parts of $I_\infty$ gives
\[
 (T(f))'(t)=f'(\phi(t))\quad(t\in I),\qquad
 T(f)(1)=T(f)^*(\omega)=f(1).
\]
We use these identities to compare the possible terminal values of sphere
points with prescribed derivative. Fix $u\in C(I)_+$ with $\su u=1$.
By Lemma~\ref{maxcoords}, there exists $f\in S_{\Sigma,\infty}^+$ with
$f'=u$ and $f(1)=s$ exactly when $J(u)\le s\le1$.
Indeed, $f(0)=s-J(u)$ must be nonnegative, and the derivative already
has norm one. The same characterization applies to $u\circ\phi$ because
$\su{u\circ\phi}=1$.

Take $s\in[J(u),1]$ and choose such an $f$. Then $T(f)$ has derivative
$u\circ\phi$ and terminal value $s$. Thus $s\in[J(u\circ\phi),1]$.

Conversely, take $s\in[J(u\circ\phi),1]$. Choose $g\in S_{\Sigma,\infty}^+$
with $g'=u\circ\phi$ and $g(1)=s$. Since $T$ is onto, $g=T(f)$
for some $f\in S_{\Sigma,\infty}^+$. The two identities above give
\[
 f(1)=g(1)=s,\qquad f'\circ\phi=g'=u\circ\phi.
\]
Since $\phi$ maps $I$ onto $I$, we have $f'=u$. Thus $s$ is a terminal
value of a sphere point with derivative $u$, so $s\in[J(u),1]$.

The two inclusions give $[J(u),1]=[J(u\circ\phi),1]$. Equality of
the left endpoints yields $J(u)=J(u\circ\phi)$. For any nonzero
$v\in C(I)_+$, apply this equality to $u=v/\su v$ and multiply by
$\su v$. The equality also holds for the zero function.
Lemma~\ref{interval} therefore gives $\phi=\Id$ or $\phi=\rho$.
In the first case, integrating the derivative from the common terminal value
gives $T(f)=f$. In the second case,
\[
 T(f)(t)=f(1)-\int_t^1 f'(1-y)\,dy=f(0)+f(1)-f(1-t)=R(f)(t)
\]
for every $t\in I$.
\end{proof}

\section{Norm-additive maps at exponent one}
\label{one-section}

For $p=1$, Lemma~\ref{peaklemma} determines $T(f)^*$ in terms of $f^*$.
However, distinct sphere points may give the same function $f^*$.
We introduce two coordinates $r_f$ and $a_f$ for $f$.
The coordinate $a_f$ records exactly what the norms of
the sums $f+h$ determine about $f$, while $r_f$
distinguishes the sphere points with the same $a_f$.

\subsection*{Coordinates on the positive unit sphere}

For $f\in S_{\Sigma,1}^+$, put
\[
 r_f=\su{f'},\qquad a_f=r_f\one-f'.
\]
Since $f(1)=1-r_f$, we have
\begin{equation}\label{f*}
 f^*=f(1)\one+f'=\one-a_f.
\end{equation}
Thus, by~\eqref{sumform}, for all $f,g\in S_{\Sigma,1}^+$,
\begin{equation}\label{one-sum}
 \|f+g\|_{\Sigma,1}
 =\su{2\cdot\one-a_f-a_g}
 =2-\min_{t\in I}\bigl(a_f(t)+a_g(t)\bigr).
\end{equation}
Here $2\cdot\one-a_f-a_g=f^*+g^*\ge0$.

We can also recover $a_f$ from these norms.
Indeed, by~\eqref{f*}, we have $a_f=\one-f^*$.
Applying~\eqref{eval-inf} and~\eqref{sumform}, we obtain
\[
 a_f(x)=2-\inf\bigl\{\|f+h\|_{\Sigma,1}:
          h\in S_{\Sigma,1}^+,\ x\in M(h)\bigr\}
 \qquad(x\in I).
\]
We claim that for any $f,g\in S_{\Sigma,1}^+$,
\[
 a_f=a_g
 \quad\Longleftrightarrow\quad
 \|f+h\|_{\Sigma,1}=\|g+h\|_{\Sigma,1}
 \quad\text{for all }h\in S_{\Sigma,1}^+.
\]
To see this, suppose first that
$\|f+h\|_{\Sigma,1}=\|g+h\|_{\Sigma,1}$
for every $h\in S_{\Sigma,1}^+$.
Since the set of functions $h$ over which the infimum
is taken depends only on $x$, the preceding formula gives
$a_f(x)=a_g(x)$ for every $x\in I$.
Hence $a_f=a_g$.
Conversely, if $a_f=a_g$, then~\eqref{one-sum} gives
$\|f+h\|_{\Sigma,1}=\|g+h\|_{\Sigma,1}$
for every $h\in S_{\Sigma,1}^+$.

For instance, the functions $f(t)=1$ and $g(t)=t/2$
satisfy $r_f=0$ and $r_g=1/2$, whereas $a_f=a_g=\zero$.

We now ask which pairs $(r,a)$ occur as $(r_f,a_f)$.
If $r_f=r$ and $a_f=a$, then
\[
 f'=r\one-a,\qquad f(1)=1-r.
\]
For a fixed $a$, the condition $f'\ge0$ gives a lower bound on $r$.
Once $f'\ge0$, the minimum of $f$ is $f(0)$, and the condition
$f(0)\ge0$ gives an upper bound on $r$.

To describe these bounds, put
\[
 q(a)=2\su a-J(a)\qquad(a\in C(I)_+)
\]
and define
\[
 \mathcal A=\{a\in C(I)_+:\min_{t\in I}a(t)=0,\ q(a)\le1\},
 \qquad
 P_a=\left[\su a,\frac{1+J(a)}2\right]\quad(a\in\mathcal A).
\]
The condition $q(a)\le1$ is equivalent to
$\su a\le(1+J(a))/2$, so each $P_a$ is nonempty.
Let
\[
 \Omega=\{(r,a)\in\RR\times\mathcal A:r\in P_a\}.
\]

For each $f\in S_{\Sigma,1}^+$, put
\[
 \Psi(f)=(r_f,a_f).
\]
For each $(r,a)\in\Omega$, define
$\Theta(r,a)\in C^1(I)$ by
\begin{equation}\label{one-reconstruct}
 \Theta(r,a)(t)
 =1-r-\int_t^1\bigl(r-a(y)\bigr)\,dy
 \qquad(t\in I).
\end{equation}

\begin{lemma}\label{fibcoords}
The map $\Psi$ is a bijection from
$S_{\Sigma,1}^+$ onto $\Omega$,
with inverse $\Theta$.
\end{lemma}

\begin{proof}
Let $f\in S_{\Sigma,1}^+$, and put
$\Psi(f)=(r,a)$.
Then $r=\su{f'}$ and $a=r\one-f'$.
We first show that $(r,a)\in\Omega$.
Since $0\le f'\le r\one$, we have $0\le a\le r\one$.
Moreover, $f'$ attains its maximum $r$ at some point $x\in I$,
so $a(x)=0$. Thus $\min_{t\in I}a(t)=0$ and $\su a\le r$.

To obtain the upper bound on $r$, recall that
$f(1)=\su f=1-r$. Since $f'=r\one-a$, we have
\[
 0\le f(0)=f(1)-\int_0^1 f'(y)\,dy
          =1-r-\bigl(r-J(a)\bigr)=1-2r+J(a).
\]
It follows that $2r-J(a)\le1$. Combining this with $\su a\le r$,
we obtain
\[
 \su a\le r\le\frac{1+J(a)}2,
 \qquad
 q(a)=2\su a-J(a)\le 2r-J(a)\le1.
\]
Hence $r\in P_a$ and $a\in\mathcal A$.
This proves that $(r,a)\in\Omega$,
so $\Psi$ is well defined.

We next show that $\Psi$ is injective.
Let $f\in S_{\Sigma,1}^+$ and put $(r,a)=\Psi(f)$.
Since $f(1)=1-r$ and $f'=r\one-a$, we have
\begin{align*}
 \Theta(\Psi(f))(t)
 &=
 \Theta(r,a)(t)
 =1-r-\int_t^1\bigl(r-a(y)\bigr)\,dy\\
 &=
 f(1)-\int_t^1 f'(y)\,dy
 =f(t)
\end{align*}
for every $t\in I$.
Thus $\Theta(\Psi(f))=f$ for every
$f\in S_{\Sigma,1}^+$, proving that $\Psi$ is injective.

To prove surjectivity of $\Psi$, fix $(r,a)\in\Omega$
and put $f=\Theta(r,a)$.
We first verify that
$f\in S_{\Sigma,1}^+$.
Since $a$ is continuous, $f\in C^1(I)$ and $f'=r\one-a$.
The lower bound $r\ge\su a$ gives $f'\ge0$.
The upper bound $r\le(1+J(a))/2$ gives
\[
 f(0)=\Theta(r,a)(0)
 =1-r-\int_0^1\bigl(r-a(y)\bigr)\,dy=1-2r+J(a)\ge0.
\]
As $f$ is nondecreasing, $f(t)\ge f(0)\ge0$ for all $t\in I$.
In particular, $\su f=f(1)=1-r$.

It remains to compute $\su{f'}$. Since $a\in\mathcal A$, we have
$a\ge0$ and $a(x)=0$ for some $x\in I$.
Hence $0\le f'\le r\one$ and $f'(x)=r$, so $\su{f'}=r$.
It follows that
\[
 \|f\|_{\Sigma,1}=\su f+\su{f'}=(1-r)+r=1.
\]
Thus $f\in S_{\Sigma,1}^+$, and its coordinates are
\[
 r_f=\su{f'}=r,\qquad a_f=r_f\one-f'=r\one-(r\one-a)=a.
\]
This proves that
$\Psi(\Theta(r,a))=(r,a)$ for every
$(r,a)\in\Omega$.
Therefore $\Psi$ is surjective and
$\Theta$ is its inverse.
\end{proof}

Write $f_{r,a}=\Theta(r,a)=\Psi^{-1}(r,a)$
for $(r,a)\in\Omega$, and define the projection
$\pi\colon\Omega\to\mathcal A$ by
\[
 \pi(r,a)=a
 \qquad((r,a)\in\Omega).
\]
For each $a\in\mathcal A$, the interval $P_a$ is nonempty,
so $\pi$ is surjective.
Since $(\pi\circ\Psi)(f)=a_f$, the fiber
of $\pi\circ\Psi$ over $a$ is
\[
 F_a=\{f\in S_{\Sigma,1}^+:a_f=a\}.
\]

Fix $a\in\mathcal A$.
We prove that $F_a=\{f_{r,a}:r\in P_a\}$.
For each $f\in F_a$, we have
$\Psi(f)=(r_f,a)\in\Omega$, so $r_f\in P_a$.
By Lemma~\ref{fibcoords},
\[
 f=\Theta(\Psi(f))=\Theta(r_f,a)=f_{r_f,a}.
\]
Thus $F_a\subseteq\{f_{r,a}:r\in P_a\}$.
Conversely, for each $r\in P_a$, we have
\[
 (r_{f_{r,a}},a_{f_{r,a}})=
 \Psi(f_{r,a})=\Psi(\Theta(r,a))=(r,a).
\]
Hence $a_{f_{r,a}}=a$, so $f_{r,a}\in F_a$.
It follows that
$F_a=\{f_{r,a}:r\in P_a\}$.
Consequently,
\[
 \Psi(F_a)
 =\{\Psi(f_{r,a}):r\in P_a\}
 =\{(r,a):r\in P_a\}
 =P_a\times\{a\}.
\]
The length of $P_a$ is
\[
 \frac{1+J(a)}2-\su a=\frac{1-q(a)}2.
\]
Since $\Psi$ maps $F_a$ bijectively onto $P_a\times\{a\}$,
we conclude that $F_a$ consists of a single point
if and only if $q(a)=1$.

\subsection*{The action on the second coordinate}

For a map $T\colon S_{\Sigma,1}^+\to S_{\Sigma,1}^+$,
define $\widetilde T\colon\Omega\to\Omega$ by
\[
 \widetilde T=\Psi\circ T\circ\Psi^{-1}.
\]
Since $f_{r,a}=\Psi^{-1}(r,a)$,
we can write
\[
 \widetilde{T}(r,a)=\Psi(T(f_{r,a}))
 =(r_{T(f_{r,a})},a_{T(f_{r,a})})
 \qquad((r,a)\in\Omega).
\]
We begin with the second coordinate.
For a homeomorphism $\phi$ of $I$, let
$C_\phi\colon C(I)\to C(I)$ be a composition operator
defined by
\[
 C_\phi(a)=a\circ\phi
 \qquad(a\in C(I)).
\]

\begin{lemma}\label{fiberhomeo}
Let $T\colon S_{\Sigma,1}^+\to S_{\Sigma,1}^+$ be surjective and
norm-additive. There is a homeomorphism $\phi$ of $I$ such that
$C_\phi$ maps $\mathcal A$ bijectively onto itself and the following
diagram commutes.
\[
 \setlength{\minCDarrowwidth}{5em}
 \begin{CD}
 S_{\Sigma,1}^+ @>{T}>> S_{\Sigma,1}^+ \\
 @V{\Psi}VV             @VV{\Psi}V \\
 \Omega @>{\widetilde T}>> \Omega \\
 @V{\pi}VV                 @VV{\pi}V \\
 \mathcal A @>{C_\phi}>> \mathcal A
 \end{CD}
\]
In particular, for every $a\in\mathcal A$,
we have
\[
 T(F_a)=F_{a\circ\phi}.
\]
\end{lemma}
\begin{proof}
By the definition of $\widetilde T$, we have
$\widetilde T\circ\Psi=\Psi\circ T$. Thus the upper square commutes.

To prove that the lower square commutes, we apply
Lemma~\ref{peaklemma} with $p=1$. It gives a homeomorphism $\phi$ of $I$
such that $T(f)^*=f^*\circ\phi$ for every $f\in S_{\Sigma,1}^+$.
By~\eqref{f*},
\[
 a_{T(f)}=\one-T(f)^*=(\one-f^*)\circ\phi=a_f\circ\phi.
\]
In particular, for $(r,a)\in\Omega$,
\[
 \pi\bigl(\widetilde T(r,a)\bigr)
 =a_{T(f_{r,a})}=a\circ\phi=C_\phi\bigl(\pi(r,a)\bigr).
\]

We check that $C_\phi$ maps $\mathcal A$ onto itself.
For any $a\in\mathcal A$, choose $r\in P_a$.
By Lemma~\ref{fibcoords},
$C_\phi(a)=a_{T(f_{r,a})}\in\mathcal A$,
proving that $C_\phi$ maps $\mathcal{A}$ into itself.
Conversely, given $b\in\mathcal A$, choose $g\in F_b$.
Since $T$ is surjective,
there exists $f\in S_{\Sigma,1}^+$ with $T(f)=g$.
Thus
\[
b=a_g=a_{T(f)}
=a_f\circ\phi=C_\phi(a_f).
\]
Therefore $C_\phi$ is surjective.
Moreover, if $a\circ\phi=b\circ\phi$, then $a=b$ since $\phi$ is
onto. This proves that $C_\phi$ is injective
and completes the proof of commutativity.

Finally, if $f\in F_a$, then $a_{T(f)}=a\circ\phi$, so
$T(F_a)\subseteq F_{a\circ\phi}$. For the reverse inclusion, take
$g\in F_{a\circ\phi}$ and choose $f$ with $T(f)=g$. Then
\[
 a_f\circ\phi=a_{T(f)}=a_g=a\circ\phi.
\]
It follows that $a_f=a$, so $f\in F_a$ and
$g=T(f)\in T(F_a)$.
Thus $T(F_a)=F_{a\circ\phi}$.
\end{proof}

\subsection*{Determining the homeomorphism}

Since $\su{a\circ\phi}=\su a$, the intervals $P_a$ and $P_{a\circ\phi}$
have the same left endpoint. To compare their right endpoints, we show
that $C_\phi(\mathcal A)=\mathcal A$ implies $J(a\circ\phi)=J(a)$.

\begin{lemma}\label{fibmeasure}
The homeomorphism $\phi$ in Lemma~\ref{fiberhomeo} satisfies
$J(u\circ\phi)=J(u)$ for every $u\in C(I)_+$. Consequently,
$\phi=\Id$ or $\phi=\rho$, and $P_{a\circ\phi}=P_a$ for every
$a\in\mathcal A$.
\end{lemma}
\begin{proof}
Let $a\in C(I)_+$ be nonzero with $\min_{t\in I}a(t)=0$.
We first show that $q(a\circ\phi)=q(a)$. Since $J(a)\le\su a$, we have
$q(a)=2\su a-J(a)\ge\su a>0$.
For $\lambda>0$, the function $\lambda a$ is nonnegative with
minimum zero, and $q(\lambda a)=\lambda q(a)$. Therefore
\[
 \lambda a\in\mathcal A
 \quad\Longleftrightarrow\quad
 \lambda q(a)\le1
 \quad\Longleftrightarrow\quad
 0<\lambda\le\frac1{q(a)}.
\]
Since $\phi$ is surjective, $a\circ\phi$ is also nonzero with minimum zero.
Applying the same criterion to $a\circ\phi$, we obtain
\[
 \lambda(a\circ\phi)\in\mathcal A
 \quad\Longleftrightarrow\quad
 0<\lambda\le\frac1{q(a\circ\phi)}.
\]

By Lemma~\ref{fiberhomeo}, both $C_\phi$ and its inverse
$C_{\phi^{-1}}$ map $\mathcal A$ onto itself. Applying $C_\phi$
in one direction and $C_{\phi^{-1}}$ in the other gives
\[
 \lambda a\in\mathcal A
 \quad\Longleftrightarrow\quad
 \lambda(a\circ\phi)\in\mathcal A.
\]
Thus the two intervals of admissible values of $\lambda$ coincide.
Their right endpoints are equal, so $q(a\circ\phi)=q(a)$.
Expanding this equality, we get
\[
 2\su{a\circ\phi}-J(a\circ\phi)=2\su a-J(a).
\]
Since $\su{a\circ\phi}=\su a$, we conclude that
$J(a\circ\phi)=J(a)$. This also holds for $a=\zero$.

Now take any $u\in C(I)_+$. Put $m=\min_{t\in I}u(t)$ and
$a=u-m\one$. Then $a\ge0$ and $\min_{t\in I}a(t)=0$, so
\[
 J(u\circ\phi)=m+J(a\circ\phi)=m+J(a)=J(u).
\]
In particular, for $a\in\mathcal A$,
\[
 P_{a\circ\phi}
 =\left[\su{a\circ\phi},\frac{1+J(a\circ\phi)}2\right]
 =\left[\su a,\frac{1+J(a)}2\right]=P_a.
\]
Finally, Lemma~\ref{interval} gives $\phi=\Id$ or $\phi=\rho$.
\end{proof}

\subsection*{The freedom within each fiber}

By Lemma~\ref{fiberhomeo}, $T(f_{r,a})\in F_{a\circ\phi}$.
Its first coordinate therefore belongs to
$P_{a\circ\phi}=P_a$ by Lemma~\ref{fibmeasure}.
We now describe the possible actions of $T$
on this coordinate.

\begin{theorem}\label{onecase}
A map $T\colon S_{\Sigma,1}^+\to S_{\Sigma,1}^+$ is surjective and
norm-additive if and only if there exist $\phi\in\{\Id,\rho\}$ and,
for each $a\in\mathcal A$, a surjection $\eta_a\colon P_a\to P_a$
such that
\[
 \widetilde T(r,a)=\bigl(\eta_a(r),a\circ\phi\bigr)
 \qquad((r,a)\in\Omega).
\]
Equivalently,
\[
 T(f_{r,a})=f_{\eta_a(r),\,a\circ\phi}
 \qquad((r,a)\in\Omega).
\]
Such a map $T$ is bijective if and only if every $\eta_a$ is injective.
\end{theorem}
\begin{proof}
Suppose first that $T$ is surjective and norm-additive.
By Lemmas~\ref{fiberhomeo} and~\ref{fibmeasure}, there is a single
$\phi\in\{\Id,\rho\}$ such that, for each $a\in\mathcal A$,
\[
 T(F_a)=F_{a\circ\phi}
 \quad\text{and}\quad P_{a\circ\phi}=P_a.
\]
Fix $a\in\mathcal A$. Since $\Psi(F_a)=P_a\times\{a\}$ and
$\widetilde T\circ\Psi=\Psi\circ T$, we have
\begin{align*}
 \widetilde T\bigl(P_a\times\{a\}\bigr)
 &=\Psi\bigl(T(F_a)\bigr)=\Psi(F_{a\circ\phi})\\
 &=P_{a\circ\phi}\times\{a\circ\phi\}
  =P_a\times\{a\circ\phi\}.
\end{align*}
For each $r\in P_a$, the preceding equality gives
$\widetilde T(r,a)\in P_a\times\{a\circ\phi\}$.
Hence there exists a unique $s\in P_a$ such that
$\widetilde T(r,a)=(s,a\circ\phi)$.
Define $\eta_a\colon P_a\to P_a$ by $\eta_a(r)=s$.
Then
\[
 \widetilde T(r,a)=\bigl(\eta_a(r),a\circ\phi\bigr)
 \qquad(r\in P_a).
\]
To prove that $\eta_a$ is surjective, let $s\in P_a$.
Since
$(s,a\circ\phi)\in P_a\times\{a\circ\phi\}
 =\widetilde T(P_a\times\{a\})$,
there exists $r\in P_a$ such that
\[
 (s,a\circ\phi)=\widetilde T(r,a)
             =(\eta_a(r),a\circ\phi).
\]
Comparing the first coordinates gives $s=\eta_a(r)$.
Thus $\eta_a$ is surjective.

Conversely, let $\phi\in\{\Id,\rho\}$ and choose a surjection
$\eta_a\colon P_a\to P_a$ for each $a\in\mathcal A$.
We first check that $(\eta_a(r),a\circ\phi)$ belongs to $\Omega$
whenever $(r,a)\in\Omega$.

Composition with $\phi$ preserves minima
and supremum norms since $\phi$ is onto. It also preserves integrals.
This is immediate for $\phi=\Id$, and for $\phi=\rho$ we have
\[
 J(a\circ\rho)=\int_0^1 a(1-y)\,dy=J(a).
\]
For $a\in\mathcal A$, we therefore have $\min_{t\in I}a(\phi(t))=0$
and $q(a\circ\phi)=q(a)\le1$, so $a\circ\phi\in\mathcal A$.
Both endpoints of the interval are preserved as well. Hence
$\eta_a(r)\in P_a=P_{a\circ\phi}$, as required.

We may therefore define
$\widetilde T\colon\Omega\to\Omega$ by
\[
 \widetilde T(r,a)
 =(\eta_a(r),a\circ\phi)
 \qquad((r,a)\in\Omega).
\]
Set $T=\Theta\circ\widetilde T\circ\Psi$.

To prove surjectivity of $T$, let $(s,b)\in\Omega$. Since
$\phi^{-1}\in\{\Id,\rho\}$, the function $a=b\circ\phi^{-1}$
belongs to $\mathcal A$. Then $a\circ\phi=b$ and $s\in P_b=P_a$.
Choose $r\in P_a$ with $\eta_a(r)=s$. This gives
$\widetilde T(r,a)=(s,b)$.
Thus $\widetilde T$ is surjective.
Since $\Psi$ and $\Theta$ are bijections,
$T$ is also surjective.

For each $f\in S_{\Sigma,1}^+$, we have
\[
 (r_{T(f)},a_{T(f)})
 =\Psi(T(f))
 =\widetilde T(\Psi(f))
 =\widetilde T(r_f,a_f)
 =\bigl(\eta_{a_f}(r_f),a_f\circ\phi\bigr).
\]
Comparing the second coordinates, we obtain
$a_{T(f)}=a_f\circ\phi$.
By~\eqref{one-sum}, for any
$f,g\in S_{\Sigma,1}^+$,
\begin{align*}
 \|T(f)+T(g)\|_{\Sigma,1}
 &=\su{2\cdot\one-a_{T(f)}-a_{T(g)}}\\
 &=\su{(2\cdot\one-a_f-a_g)\circ\phi}\\
 &=\su{2\cdot\one-a_f-a_g}=\|f+g\|_{\Sigma,1},
\end{align*}
where the third equality follows from the surjectivity of $\phi$.
Thus $T$ is norm-additive.

Finally, $T$ is injective if and only if $\widetilde T$ is injective,
since $\Psi$ is a bijection. Suppose that every $\eta_a$ is injective
and $\widetilde T(r,a)=\widetilde T(s,b)$. Comparing second coordinates
gives $a\circ\phi=b\circ\phi$, so $a=b$. Comparing first coordinates
now gives $\eta_a(r)=\eta_a(s)$, so $r=s$.
Conversely, if $\eta_a(r)=\eta_a(s)$
for some $a\in\mathcal A$ and distinct $r,s\in P_a$,
then
\[
 \widetilde T(r,a)
 =(\eta_a(r),a\circ\phi)
 =(\eta_a(s),a\circ\phi)
 =\widetilde T(s,a).
\]
Thus $\widetilde T$, and hence $T$, is not injective.
\end{proof}

For $f\in S_{\Sigma,1}^+$, write $(r,a)=\Psi(f)$.
Since $T=\Theta\circ\widetilde T\circ\Psi$, we have
\[
 T(f)=\Theta(\widetilde T(\Psi(f)))
     =\Theta(\widetilde T(r,a))
     =\Theta(\eta_a(r),a\circ\phi).
\]
Thus, by~\eqref{one-reconstruct},
\[
 T(f)(t)
 =\Theta(\eta_a(r),a\circ\phi)(t)
 =1-\eta_a(r)
   -\int_t^1\bigl(\eta_a(r)-a(\phi(y))\bigr)\,dy
\]
for every $t\in I$.

To obtain a noninjective example, take $\phi=\Id$ and let
$\eta_a$ be the identity on $P_a$ for every $a\ne\zero$.
For $a=\zero$, we have $P_{\zero}=[0,1/2]$ and
\[
 f_{r,\zero}(t)=1-2r+rt
 \qquad(0\le r\le1/2,\ t\in I).
\]
Define $\eta_{\zero}(r)=\min\{2r,1-2r\}$. Its restriction to
$[0,1/4]$ maps onto $[0,1/2]$, and
$\eta_{\zero}(0)=\eta_{\zero}(1/2)=0$.
By Theorem~\ref{onecase}, $T$ is surjective and norm-additive.
The distinct functions $t\mapsto 1$ and $t\mapsto t/2$ correspond to
the endpoints of $P_{\zero}$ and both have image $\one$.

\section*{Statements and Declarations}

\paragraph{Funding.}
Takeshi Miura was supported by the Japan Society for the
Promotion of Science (JSPS) through KAKENHI Grant Number
JP25K07028.

\paragraph{Competing interests.}
The authors declare that they have no relevant financial or
non-financial interests to disclose.

\paragraph{Data availability.}
No datasets were generated or analysed during the current study.

\paragraph{Use of generative AI.}
During manuscript preparation, ChatGPT was used to help organize
the presentation of the proofs and draft some explanatory passages.
The authors reviewed the resulting text, verified the mathematical
arguments, and take responsibility for the final manuscript.

\end{document}